\documentclass{article}
\usepackage{graphicx} 

\usepackage{amsmath, amssymb, amsthm, mathrsfs}

\usepackage{fullpage}
\usepackage{bbm}
\usepackage{tikz}
\usepackage{stmaryrd}
\usepackage{mathtools}
\usepackage{array}
\usepackage[colorlinks=true,
linkcolor=blue,citecolor=blue,
urlcolor=blue]{hyperref}

\allowdisplaybreaks

\newtheorem{theorem}{Theorem}
\newtheorem{lemma}[theorem]{Lemma}

\newtheorem{proposition}[theorem]{Proposition}
\theoremstyle{definition}

\theoremstyle{remark}

\newcommand{\cF}{\mathcal{F}}
\newcommand{\cH}{\mathcal{H}}
\newcommand{\cA}{\mathcal{A}}
\newcommand{\cB}{\mathcal{B}}

\newcommand{\cR}{\mathcal{R}}
\newcommand{\cL}{\mathcal{L}}

\title{A minimum degree theorem for nontrivial $d$-wise $t$-intersecting families}
\author{William Linz\thanks{University of Memphis, Memphis, TN, USA. ({\tt wlinz1@memphis.edu}).}}
\date{\today}

\begin{document}

\maketitle

\begin{abstract}
    Let $\cF \subset \binom{[n]}{k}$ be a nontrivial $t$-intersecting family and let $\delta(\cF)$ denote the minimum degree of $\cF$. We prove a minimum degree version of the $t$-intersecting Hilton-Milner theorem proved by Frankl and Ahlswede-Khachatrian. Specifically, we prove that if $n\ge 10t^2k^4$, then \[\delta(\cF) \le \max\{\delta(\cH(n, k, t)), \delta(\cA(n, k, t))\},\] where $\cH(n, k, t)$ and $\cA(n, k, t)$ are the two extremal constructions appearing in the $t$-intersecting Hilton-Milner theorem. As a corollary, we also prove a minimum degree theorem for nontrivial $d$-wise $t$-intersecting families, which answers a question of O'Neill and Verstra\"ete. 
\end{abstract}

\section{Introduction}

Throughout this paper, we use the convention that $\binom{a}{b} = 0$ when $b < 0$ or $b > a$. For integers $n \ge k\ge 1$, the family of $k$-element subsets of the set $[n]:= \{1, \ldots, n\}$ is denoted by $\binom{[n]}{k}$. A family of sets $\cF \subset \binom{[n]}{k}$ is \emph{$d$-wise $t$-intersecting} if $|F_1 \cap \cdots \cap F_d| \ge t$ for any $d$ (not necessarily distinct) sets $F_1, F_2, \ldots, F_d \in \cF$. If $d=2$, $\cF$ is simply called $t$-intersecting; if $t=1$, then $\cF$ is called ($d$-wise) intersecting. The trivial $t$-intersecting families are the subfamilies of the \emph{$t$-stars}, which consist of all sets $F \in \binom{[n]}{k}$ that contain a fixed $t$-set $T$. The classical Erd\H{o}s-Ko-Rado theorem~\cite{EKR, Wil} states that the $t$-stars are the maximum size $t$-intersecting $k$-uniform families when $n$ is sufficiently large. 

A ($d$-wise) $t$-intersecting family $\cF$ is \emph{nontrivial} if $\left|\cap_{F\in \cF} F\right| \le t-1$. Define the nontrivial $t$-intersecting families $\cH(n, k, t)$ and $\cA(n, k, t)$ as 

\[\cH(n, k, t):= \left\{F\in \binom{[n]}{k}: [t] \subset F, F\cap [t+1, k+1]\neq \emptyset\right\} \cup \{[k+1] \setminus \{i\}: i\in [t]\}\]
and
\[\cA(n, k, t) := \left\{F\in \binom{[n]}{k}: |F\cap [t+2]| \ge t+1\right\}.\]

Hilton and Milner~\cite{HM} showed that the family $\cH(n, k, 1)$ is the unique maximum-size $k$-uniform nontrivial intersecting family when $k\ge 4$ and $n > 2k$. 

\begin{theorem}[Hilton-Milner]\label{thm:hm}
Let $n$ and $k$ be positive integers and let $\cF \subset \binom{[n]}{k}$ be a nontrivial intersecting family. Then, for $n > 2k$, 
\[|\cF|\le \binom{n-1}{k-1} - \binom{n-k-1}{k-1} + 1.\]
If $k\ge 4$, equality holds only if $\cF \cong \cH(n, k, 1)$.  If $k=3$, equality holds only if $\cF\cong\cH(n, 3, 1)$ or $\cF\cong \cA(n, 3, 1)$.
\end{theorem}

Frankl~\cite{Frankl1978} subsequently proved that for sufficiently large $n$, the maximum size nontrivial $t$-intersecting family is either $\cA(n, k, t)$ or $\cH(n, k, t)$. Ahlswede and Khachatrian~\cite{AK2} proved that these are the maximum-size nontrivial $t$-intersecting $k$-uniform families in the optimal range $n\ge (t+1)(k-t+1)$. 

\begin{theorem}[$t$-intersecting Hilton-Milner theorem]\label{thm:tinthm}
Let $\cF \subset \binom{[n]}{k}$ be a nontrivial $t$-intersecting family with $k> t \ge 2$. For $n \ge (t+1)(k-t+1)$, we have
\[|\cF| \le \max\{|\cH(n, k, t)|, |\cA(n, k, t)|\}.\]
Furthermore, equality holds only if $\cF \cong \cH(n, k, t)$ or $\cF\cong \cA(n, k, t)$, depending on which family has larger size. 
\end{theorem}

The main purpose of this note is to prove a minimum degree version of the $t$-intersecting Hilton-Milner theorem.  For a family $\cF \subset \binom{[n]}{k}$ and an element $x\in [n]$, the \emph{degree} of $x$ in $\cF$ is \[d_{\cF}(x):= |\{F\in \cF: x\in F\}|.\]
The \emph{minimum degree} of $\cF$ is 
\[\delta(\cF):=\min_{x\in [n]}d_{\cF}(x).\]

There has been much recent work on obtaining minimum degree analogues of classical theorems from extremal set theory. Huang and Zhao~\cite{HZhao} obtained a minimum degree version of the Erd\H{o}s-Ko-Rado theorem by an argument utilizing the eigenspaces of the Kneser graphs. Combinatorial proofs of Huang and Zhao's result in a slightly weaker range were given by Frankl and Tokushige~\cite{FT} and Kupavskii~\cite{Kup}. A minimum degree version of the Hilton-Milner theorem was subsequently obtained by Frankl, Han, Huang and Zhao~\cite{FHHZ} and by Kupavskii~\cite{Kup}. More recently, Huang and Zhang~\cite{HZhang} investigated a $d$-degree version of the Erd\H{o}s-Ko-Rado theorem. 

To our knowledge, minimum degree theorems for $t$-intersecting families have not previously appeared in the literature when $t\ge 2$. Although it is not our primary aim, we note that the $t$-intersecting Hilton-Milner theorem  quickly implies that the $t$-stars have the largest minimum degree among $t$-intersecting families when $n \ge k(k+1)$. 

\begin{proposition}\label{prop:tintmindeg}
Let $\cF \subset \binom{[n]}{k}$ be a $t$-intersecting family. If $n\ge k\max\{k-t+2, t+2\}$, then 
\[\delta(\cF) \le \binom{n-t-1}{k-t-1}.\]
Equality is attained if $\cF \cong \left\{F \in \binom{[n]}{k}: [t] \subset F\right\}$.
\end{proposition}

Before giving the short proof of Proposition~\ref{prop:tintmindeg}, we note the easy averaging inequality 
\begin{equation}\label{eqn:delta}
\delta(\cF) \le \frac{k|\cF|}{n},
\end{equation}
which follows from the equation $\sum_{x\in [n]}d_{\cF}(x) = k|\cF|$ and the pigeonhole principle. 

\begin{proof}[Proof of Proposition~\ref{prop:tintmindeg}]
If $\cF$ is contained in a $t$-star, then monotonicity of degrees under adding edges implies the required upper bound. 

Otherwise, $\cF$ is nontrivial $t$-intersecting. If $k=t+1$, then $\cF$ is a subfamily of $\cA(n, t+1, t) \cong \binom{[t+2]}{t+1}$, and $\delta(\cF) = 0 < \binom{n-t-1}{(t+1)-t-1} = 1$. Now assume that $k\ge t+2$. Then by Theorems~\ref{thm:hm} and \ref{thm:tinthm}, we have that
\[|\cF| \le \max\{|\cH(n, k, t)|, |\cA(n, k, t)|\}.\]
Using Pascal's identity, we have
\begin{align*}
    |\cH(n, k, t)| &= \binom{n-t}{k-t} - \binom{n-k-1}{k-t} + t \\
    &\le (k-t+1)\binom{n-t-1}{k-t-1} + t \\
    &\le (k-t+2)\binom{n-t-1}{k-t-1}.
\end{align*}
We also obtain 
\begin{align*}
    |\cA(n, k, t)| & = (t+2)\binom{n-t-2}{k-t-1} + \binom{n-t-2}{k-t-2} \\
    &\le (t+2)\binom{n-t-1}{k-t-1}.
\end{align*}
Hence, by \eqref{eqn:delta}, 
\[\delta(\cF) \le \frac{k|\cF|}{n} \le \frac{k\cdot\max\{k-t+2, t+2\}}{n}\binom{n-t-1}{k-t-1} \le \binom{n-t-1}{k-t-1}.\]
\end{proof}

A slightly more careful averaging argument can further reduce the threshold to $n \ge C_tk^2/\log k$, where $C_t$ only depends on $t$. It would be interesting to prove that $t$-stars have maximal minimum degree when $n\ge Ckt$ for some absolute constant $C$. 

For nontrivial $t$-intersecting families, a natural conjecture is that one of $\cH(n, k, t)$ or $\cA(n, k, t)$ should have maximal minimum degree when $n$ is sufficiently large. Our main theorem confirms this. 

\begin{theorem}\label{thm:degnontriv}
Let $n, k, t$ be integers with $k\ge t+1\ge 2$ and $n\ge 10 t^2k^4$. If $\cF \subset \binom{[n]}{k}$ is a nontrivial $t$-intersecting family, then 
\[\delta(\cF) \le \max\{\delta(\cH(n, k, t)), \delta(\cA(n, k, t))\}.\]
Equality holds only if $\cF$ is contained in a copy of $\cH(n, k, t)$ or a copy of $\cA(n, k, t)$. 
\end{theorem}

Note that \[\delta(\cH(n, k, t)) = \binom{n-t-1}{k-t-1} - \binom{n-k-2}{k-t-1}\] and \[\delta(\cA(n, k, t)) = (t+2)\binom{n-t-3}{k-t-2} + \binom{n-t-3}{k-t-3}.\]  It can be checked that $\delta(\cA(n, k, t)) \ge \delta(\cH(n, k, t))$ when $k\le 2t+1$, and $\delta(\cH(n, k, t)) \ge \delta(\cA(n, k, t))$ when $n$ is sufficiently large and $k \ge 2t+2$, so both extremal constructions are necessary. Equality can hold in Theorem~\ref{thm:degnontriv} for proper subfamilies of $\cH(n, k, t)$ or $\cA(n, k, t)$. Indeed, deleting some edges in $\cH(n, k, t) \cap \binom{[k+1]}{k}$ will not change the minimum degree, and the family remains nontrivial $t$-intersecting provided that not all of the edges in the exceptional set $\{[k+1] \setminus \{i\}: i\in [t]\}$ are deleted. Similarly, if $k=t+2$, then deleting the edge $[t+2]$ leaves a proper subfamily of $\cA(n, t+2, t)$ which is nontrivial $t$-intersecting and has the same minimum degree. 

It would be interesting to further improve the dependence on $k$ and $t$ in the range for $n$ in Theorem~\ref{thm:degnontriv}. The constant $10$ in the range is not optimized and has been chosen primarily for convenience.

 Theorem~\ref{thm:degnontriv} readily extends to give a minimum degree theorem for nontrivial $d$-wise $t$-intersecting families. This answers in strong form a question of O'Neill and Verstra\"ete~\cite{OV}. O'Neill and Verstra\"ete proved that if $\cF \subset \binom{[n]}{k}$ is a nontrivial $d$-wise intersecting family, then for $n$ sufficiently large, $|\cF| \le \max\{|\cA(n, k, d-1)|, |\cH(n, k, d-1)|\}$.  They subsequently asked whether an analogous minimum degree theorem holds for sufficiently large $n$. 

\begin{theorem}\label{thm:degnontrivdwisetint}
Let $n, k, t, d$ be integers with $t\ge 1$, $d\ge 2$, $k \ge t+d-1$, and $n\ge 10 k^4(t+d-2)^2$. If $\cF \subset \binom{[n]}{k}$ is a nontrivial $d$-wise $t$-intersecting family, then 
\[\delta(\cF) \le \max\{\delta(\cH(n, k, t+d-2)), \delta(\cA(n, k, t+d-2))\}.\]
Equality holds only if $\cF$ is contained in a copy of $\cH(n, k, t+d-2)$ or in a copy of $\cA(n, k, t+d-2)$. 
\end{theorem}

We recall the simple observation that every nontrivial $d$-wise $t$-intersecting family is also nontrivial $(t+d-2)$-intersecting (see \cite{BaL}). 

\begin{proposition}\label{prop:nontrivdwisetint}
Every nontrivial $d$-wise $t$-intersecting family is a nontrivial $(t+d-2)$-intersecting family.
\end{proposition}

Theorem~\ref{thm:degnontriv} and Proposition~\ref{prop:nontrivdwisetint} immediately imply Theorem~\ref{thm:degnontrivdwisetint}. The rest of this paper is devoted to proving Theorem~\ref{thm:degnontriv}. 

\section{The proof of Theorem~\ref{thm:degnontriv}}

Let $\cF \subset \binom{[n]}{k}$ be a nontrivial $t$-intersecting family. A \emph{$t$-cover} is a set $A \subset [n]$ such that $|F\cap A| \ge t$ for all $F\in \cF$. The \emph{$t$-covering number} $\tau_t(\cF)$ is the smallest size of a $t$-cover of $\cF$. Every nontrivial $t$-intersecting family $\cF$ satisfies $\tau_t(\cF) \ge t+1$. The $t$-covering number is a useful parameter in studying the structure of nontrivial $t$-intersecting families~\cite{CLW, ZLW}. 

 We split the remainder of the proof according to the $t$-covering number of $\cF$. In the case that $\tau_t(\cF) = t+1$, we use a variant of the $\Delta$-system method employed by Frankl~\cite{Frankl1978} in his proof of the large $n$ $t$-intersecting Hilton-Milner theorem (see also the survey of F\"uredi~\cite{Fur} for a different exposition of Frankl's proof and the paper of Kostochka and Mubayi~\cite{KM} for further applications of the $\Delta$-system method to the study of nontrivial intersecting families). In the case that $\tau_t(\cF)\ge t+2$, we use recently proved upper bounds on the size of such a family $\cF$ together with the averaging inequality~\eqref{eqn:delta}. 
 
 We assume throughout this section that $k\ge t+2$, as the case $k=t+1$ will be handled separately at the end of the proof. 

\subsection{Case 1: \texorpdfstring{$\tau_t(\cF) = t+1$.}{}}

Choose a minimum size $t$-cover $T$ with $|T| = t+1$. We may assume that all $k$-sets containing $T$ are in $\cF$, as adding any such sets not already contained in $\cF$ cannot decrease the minimum degree of $\cF$, preserves the intersection property, and preserves the $t$-covering number of $\cF$. 

Since $T$ is a $t$-cover of $\cF$, every set in $\cF$ misses at most one element of $T$. For each $i\in T$, we define the \emph{residual family} of $i$ by  
\[\cB_i = \left\{B \in \binom{[n] \setminus T}{k-t}: (T\setminus \{i\}) \cup B\in \cF\right\}.\]

In particular, we have 
\[\cF = \left\{T \cup R: R\in \binom{[n] \setminus T}{k-t-1}\right\} \cup \bigcup_{i\in T}\{(T\setminus \{i\}) \cup B: B\in \cB_i\}.\]

As all $k$-sets containing $T$ are in $\cF$, it follows that for each $x \in [n] \setminus T$, we have
\begin{equation}\label{eqn:degrees}
d_{\cF}(x) = \binom{n-t-2}{k-t-2} + \sum_{i\in T}d_{\cB_i}(x).
\end{equation}

\subsubsection{Sunflower centers}

By the nontriviality of $\cF$, at least two of the residual families $(\cB_i)_{i\in T}$ are nonempty. Furthermore, for $i\neq j$, the families $\cB_i$ and $\cB_j$ are cross-intersecting, as $T\setminus \{i\}$ and $T\setminus \{j\}$ intersect in only $t-1$ elements. 

Choose two distinct elements $a, b \in T$ for which $\cB_a$ and $\cB_b$ are nonempty, and pick sets $B_a\in \cB_a$ and $B_b \in \cB_b$. Define 
\[S = B_a \cup B_b.\]
Since all of the residual families $\cB_i$ are cross-intersecting, it follows that for each $i$, every set $B \in \cB_i$ has nonempty intersection with $S$. 

Recall that an \emph{$r$-sunflower} is a set of $r$ sets $E_1, \ldots, E_r$ for which there is a set $Y$ such that $E_p\cap E_q = Y$ whenever $p\neq q$. The set $Y$ is called the \emph{core} of the sunflower. For each $i\in T$, we call an element $y\in [n] \setminus T$ a \emph{heavy singleton center} of $\cB_i$ if $\cB_i$ contains a $(k-t+1)$-sunflower with core $\{y\}$. 

We denote the set of heavy singleton centers of $i$ by $H_i$. We first show that each $H_i$ must be contained in $S$. 

\begin{lemma}\label{lem:forcing}
    If $y\in H_i$ and $j\neq i$, then every $B \in \cB_j$ contains $y$. Consequently, $H_i \subseteq S$. 
\end{lemma}

\begin{proof}
Assume that some $B\in B_j$ does not contain $y$. Then, by cross-intersection, $B$ must have nonempty intersection with each of the $k-t+1$ disjoint sets $E_p \setminus \{y\}$, implying that $|B| \ge k-t+1$, which is a contradiction. It follows that either $y\in B_a$ or $y\in B_b$, whence $y\in S$, implying that $H_i \subseteq S$. 
\end{proof}

We next show that if $\cF$ is not contained in a family isomorphic to $\cA(n, k, t)$ or $\cH(n, k, t)$, then $\cF$ cannot contain too many heavy singleton centers. 

\begin{lemma}\label{lem:fewhvycntrs}
At least one of the following holds:
\begin{itemize}
    \item[(i)] $\cF$ is contained in a copy of $\cA(n, k, t)$;
    \item[(ii)] $\cF$ is contained in a copy of $\cH(n, k, t)$;
    \item[(iii)] $\sum_{i\in T}|H_i| \le k-t-1$. 
\end{itemize}
\end{lemma}

\begin{proof}
    We suppose first that for distinct $i, j \in T$, both $H_i$ and $H_j$ are nonempty. Choose $y\in H_i$ and $z\in H_j$. By Lemma~\ref{lem:forcing}, every set in $\cB_i$ necessarily contains $z$. On the other hand, since $H_i$ is nonempty, there exist $k-t+1$ sets in $\cB_i$ whose pairwise intersections are $\{y\}$, so it follows that $y=z$. Repeating the same argument for each pair of distinct heavy singleton centers shows that each nonempty $H_{\ell}$ must necessarily equal $\{y\}$. By Lemma~\ref{lem:forcing}, every set in each nonempty $\cB_i$ must necessarily contain $y$, so each set in $\cF$ contains at least $t+1$ elements from $T\cup \{y\}$, implying that $\cF$ is contained in a copy of $\cA(n, k, t)$. 

    Now suppose that exactly one $H_i$ is nonempty. Every set in each nonempty residual family $\cB_j$ contains all of the elements of $H_i$ when $j\neq i$, so $|H_i| \le k-t$. Suppose $|H_i| = k-t$. Then every nonempty $\cB_j$ with $j\neq i$ contains the set $H_i$. Since $\cB_i$ is cross-intersecting with $\cB_j$, we get that every set $B\in \cB_i$ must have nonempty intersection with $H_i$. Set $D = T\setminus \{i\}$ and $U = H_i \cup \{i\}$. Then it follows that $\cF$ is a subfamily of 
    \[\left\{F\in \binom{[n]}{k}: D\subseteq F, F\cap U \neq \emptyset\right\} \cup \left\{(D\setminus \{j\}) \cup U: j\in D\right\},\]
    which is a copy of $\cH(n, k, t)$. 

    In the remaining cases, either no residual family has a heavy singleton center or there is exactly one nonempty $H_i$ and $|H_i| \le k-t-1$. In either case, $\cF$ satisfies (iii). 
\end{proof}

\subsubsection{Bounding the degrees}

We next obtain an upper bound on the number of sets in residual families which do not contain a heavy singleton center. 

\begin{lemma}\label{lem:residualsets}
    For each $i\in T$, let $\cR_i := \{B\in \cB_i: B\cap H_i = \emptyset\}.$ Then,
    \[|\cR_i| \le (2(k-t)^3-(k-t))\binom{n-t-3}{k-t-2}.\]
\end{lemma}

\begin{proof}
    Every set $B \in \cB_i$ has nonempty intersection with $S$. Note that the number of sets $B$ in $\cR_i$ with $|B \cap S| \ge 2$ is at most $\binom{|S|}{2}\binom{n-t-3}{k-t-2}$. 
    
    We now count the number of sets $B\in \cR_i$ with $|B\cap S|=1$. For each such $B$, by definition its unique intersection point with $S$ must be in $S\setminus H_i$. For each $y\in S \setminus H_i$, we therefore consider
    \[\cL_y = \{B \setminus \{y\}: B\in \cB_i,\, B\cap S = \{y\}\} \subseteq \binom{[n] \setminus (T\cup S)}{k-t-1}.\]
    The family $\cL_y$ has matching number at most $k-t$, as a matching of size $k-t+1$ would correspond to a $(k-t+1)$-sunflower with core $\{y\}$ in $\cB_i$, contrary to the assumption that $y\notin H_i$. Choose a maximal matching in $\cL_y$. The union of the sets in the matching has at most $(k-t)(k-t-1)$ elements and also has nonempty intersection with every set in $\cL_y$, so
    \begin{equation}\label{eqn:ly}
    |\cL_y| \le (k-t)(k-t-1)\binom{n-(t+1)-|S|-1}{k-t-2} \le (k-t)(k-t-1)\binom{n-t-3}{k-t-2}.
    \end{equation}
    Summing the upper bound in \eqref{eqn:ly} over all $y \in S\setminus H_i$, we obtain that the number of sets $B\in \cR_i$ with $|B\cap S|=1$ is at most $|S|(k-t)(k-t-1)\binom{n-t-3}{k-t-2}$. Adding in the contribution from the sets $B$ with $|B\cap S| \ge 2$, and using the inequality $|S| \le 2(k-t)$, we obtain
    \begin{align*}
        |\cR_i| & \le |S|(k-t)(k-t-1)\binom{n-t-3}{k-t-2} + \binom{|S|}{2}\binom{n-t-3}{k-t-2}\\
        &\le \left(\binom{2(k-t)}{2} + 2(k-t)^2(k-t-1)\right)\binom{n-t-3}{k-t-2}\\
        &=(2(k-t)^3-(k-t))\binom{n-t-3}{k-t-2}.
    \end{align*}
\end{proof}

\begin{proposition}\label{prop:t+1coverbd}
Suppose $n\ge 10t^2k^4$, $\tau_t(\cF) = t+1$, and $\cF$ is contained in neither a copy of $\cH(n, k, t)$ nor a copy of $\cA(n, k, t)$. Then $\delta(\cF) < \delta(\cH(n, k, t))$. 
\end{proposition}

\begin{proof}
Recall that we may assume $\cF$ contains all $k$-sets which contain the $t$-cover $T$. By Lemma~\ref{lem:fewhvycntrs}, we may further assume that $\sum_{i\in T}|H_i| \le k-t-1$. By Lemma~\ref{lem:residualsets}, we have that 
\[\sum_{i\in T}|\cR_i| \le (t+1)(2(k-t)^3-(k-t))\binom{n-t-3}{k-t-2}.\]
We now average the degrees of vertices from $[n] \setminus (T\cup S)$ in the exceptional residual families $\cR_i$. Each set in every family $\cR_i$ contains at most $k-t$ elements of $[n] \setminus (T\cup S)$, so by the pigeonhole principle, there is some $x \in [n] \setminus (T\cup S)$ for which 
\begin{equation}\label{eqn:sumri}
\sum_{i\in T}d_{\cR_i}(x) \le \frac{(t+1)(2(k-t)^4-(k-t)^2)}{(n-t-1)-2(k-t)}\binom{n-t-3}{k-t-2}.
\end{equation}

Every set in $\cB_i \setminus \cR_i$ contains at least one heavy singleton center, and $H_i \subset S$ by Lemma~\ref{lem:forcing}. Therefore, we have
\[d_{\cB_i}(x) \le |H_i| \binom{n-t-3}{k-t-2} + d_{\cR_i}(x).\]
By \eqref{eqn:degrees}, \eqref{eqn:sumri} and Lemma~\ref{lem:fewhvycntrs}, we obtain
\begin{equation}\label{eqn:deltaub}
\delta(\cF) \le d_{\cF}(x) \le \binom{n-t-2}{k-t-2} + \left(k-t-1+\frac{(t+1)(2(k-t)^4 - (k-t)^2)}{n-2k+t-1}\right)\binom{n-t-3}{k-t-2}.
\end{equation}
We compare the right-hand side of \eqref{eqn:deltaub} with $\delta(\cH(n, k, t))$. We have 
\begin{align}
    \delta(\cH(n, k, t)) &= \binom{n-t-2}{k-t-2} + \binom{n-t-2}{k-t-1} - \binom{n-k-2}{k-t-1} \nonumber\\
    & = \binom{n-t-2}{k-t-2} + \sum_{j=0}^{k-t-1}\binom{n-t-j-3}{k-t-2} \nonumber\\
    &\ge \binom{n-t-2}{k-t-2} + \sum_{j=0}^{k-t-1}\left(\binom{n-t-3}{k-t-2} - j \binom{n-t-4}{k-t-3}\right) \nonumber\\
    &=\binom{n-t-2}{k-t-2}+ (k-t)\binom{n-t-3}{k-t-2} - \binom{k-t}{2}\binom{n-t-4}{k-t-3}.\label{eqn:hnkt}
\end{align}
The second-to-last line in the previous calculation is justified by noting that for each $0\le j\le k-t-1$, we have 
\[\binom{n-t-3}{k-t-2} - \binom{n-t-j-3}{k-t-2} = \sum_{i=0}^{j-1}\binom{n-t-i-4}{k-t-3} \le j \binom{n-t-4}{k-t-3}.\]

Observe that $\binom{k-t}{2}\binom{n-t-4}{k-t-3} = \binom{k-t}{2}\frac{k-t-2}{n-t-3}\binom{n-t-3}{k-t-2}$. Since $n\ge 10t^2k^4$, we have $n-t-3 \ge 9t^2k^4$, and so
\begin{equation}\label{eqn:e2}
\binom{k-t}{2}\frac{k-t-2}{n-t-3} \le \frac{k^3}{2(n-t-3)}\le \frac{k^3}{18k^4t^2} < \frac{1}{18} < \frac{1}{4}.
\end{equation}

Also, since we have $n\ge 10t^2k^4$ and $2k+1 \le k^4$, we obtain that $n-2k+t-1 \ge 10t^2k^4 -(2k+1) \ge 9t^2k^4$. Since $t+1\le 2t$, it follows that 
\begin{equation}\label{eqn:e1}
\frac{(t+1)(2(k-t)^4 - (k-t)^2)}{n-2k+t-1} \le \frac{2t(2k^4)}{9t^2k^4} = \frac{4}{9t} \le \frac49 < \frac12.
\end{equation}
Combining \eqref{eqn:e2} with \eqref{eqn:hnkt} and \eqref{eqn:e1} with \eqref{eqn:deltaub}, we obtain
\begin{align*}
    \delta(\cF) & \le \binom{n-t-2}{k-t-2} + \left(k-t-1 + \frac12\right)\binom{n-t-3}{k-t-2}\\
    & < \binom{n-t-2}{k-t-2} + \left(k-t -\frac14\right)\binom{n-t-3}{k-t-2} \\
    &\le \delta(\cH(n, k, t)). 
\end{align*}
\end{proof}

\subsection{Case 2: \texorpdfstring{$\tau_t(\cF) \ge  t+2$.}{}}

In the case that $\tau_t(\cF) \ge t+2$, Yao, Liu and Wang~\cite[Theorem 1.1]{YLW} and Frankl~\cite[Theorem 1.8]{Fra} have proved upper bounds on $|\cF|$. The key point is that their upper bounds save a power of $n$, so we can obtain the desired upper bound on $\delta(\cF)$ simply by using the averaging inequality \eqref{eqn:delta}.  

\subsubsection{The case \texorpdfstring{$k-t\ge 3$}{}}

We now state the upper bound of Yao, Liu and Wang~\cite[Theorem 1.1]{YLW} on the maximum size of a $t$-intersecting family $\cF$ with $\tau_t(\cF) \ge t+2$. 

\begin{theorem}[Yao--Liu--Wang]\label{thm:ylw}
Let $\cF \subset \binom{[n]}{k}$ be a $t$-intersecting family with $\tau_t(\cF) \ge t+2$. If $k\ge t+3$ and $n\ge \binom{t+3}{2}(k-t+1)^4$, then 
\[|\cF| \le \max\{f_1(n, k, t), f_2(n, k, t), f_3(n, k, t)\},\]
where
\[f_1(n, k, t) = \binom{n-t}{k-t} - 3\binom{n-k-1}{k-t} + \binom{n-k-2}{k-t} + \binom{n-2k+t-1}{k-t} + 3;\]
\[f_2(n, k, t) = \binom{n-t-2}{k-t-2} + (t+2)\left(\binom{n-t-2}{k-t-1} - \binom{n-k-2}{k-t-1}\right) + \binom{t+2}{2}; \]
and 
\[f_3(n, k, t) = \binom{t+4}{2}\binom{n-t-4}{k-t-2} + (t+4)\binom{n-t-4}{k-t-3}+\binom{n-t-4}{k-t-4}.\]
\end{theorem}

The functions $f_1, f_2, f_3$ in Theorem~\ref{thm:ylw} are the cardinalities of three specific constructions of $t$-intersecting families with $t$-covering number $t+2$. For our purpose, we only need the functions $f_1, f_2, f_3$ themselves. 

\begin{lemma}\label{lem:kt+3ub}
    If $k-t \ge 3$, $\tau_t(\cF) \ge t+2$, and $n\ge \binom{t+3}{2}(k-t+1)^4$, then 
    \[|\cF| \le (k+3)^2\binom{n-t-2}{k-t-2}.\]
\end{lemma}

\begin{proof}
    By Theorem~\ref{thm:ylw}, we need to show that \[\max\{f_1, f_2, f_3\} \le (k+3)^2\binom{n-t-2}{k-t-2}.\] We prove the three individual inequalities \[f_1 \le (k+3)^2\binom{n-t-2}{k-t-2},\, f_2 \le (k+3)^2\binom{n-t-2}{k-t-2}\, \text{ and } f_3 \le (k+3)^2\binom{n-t-2}{k-t-2}.\]

    For the first function, we observe that 
    \begin{align}
        f_1(n, k, t)&=\binom{n-t}{k-t} - 3\binom{n-k-1}{k-t} + \binom{n-k-2}{k-t} + \binom{n-2k+t-1}{k-t} + 3 \nonumber \\
        &=\left(\binom{n-t}{k-t} - \binom{n-k-1}{k-t} - \binom{n-k}{k-t} + \binom{n-2k+t-1}{k-t} + 3\right) \nonumber\\
        &\,\, + \left(\binom{n-k}{k-t} - 2\binom{n-k-1}{k-t} + \binom{n-k-2}{k-t}\right) \label{eqn:expansion}
    \end{align}

    Each of the two expressions in parentheses in \eqref{eqn:expansion} can be handled separately. For the first part, by using Pascal's identity several times, we obtain 
    \begin{align}
        &\binom{n-t}{k-t} - \binom{n-k-1}{k-t} - \left(\binom{n-k}{k-t} - \binom{n-2k+t-1}{k-t}\right) \nonumber\\
        & = \sum_{i=1}^{k-t+1}\binom{n-t-i}{k-t-1} - \sum_{i=1}^{k-t+1}\binom{n-k-i}{k-t-1} \nonumber\\
        & = \sum_{i=1}^{k-t+1}\sum_{j=1}^{k-t}\binom{n-t-i-j}{k-t-2} \nonumber\\
        &\le (k-t+1)(k-t)\binom{n-t-2}{k-t-2}, \label{eqn:expansion1}
    \end{align}
    where the last inequality follows from the observation that each individual summand is at most $\binom{n-t-2}{k-t-2}$. For the second part of \eqref{eqn:expansion}, two applications of Pascal's identity give
    \begin{equation}\label{eqn:expansion2}
    \binom{n-k}{k-t} - 2\binom{n-k-1}{k-t} + \binom{n-k-2}{k-t} = \binom{n-k-2}{k-t-2} \le \binom{n-t-2}{k-t-2}
    \end{equation}

    It follows from \eqref{eqn:expansion1} and \eqref{eqn:expansion2} that
    \begin{align*}
        f_1(n, k, t) &\le ((k-t+1)(k-t)+1)\binom{n-t-2}{k-t-2} + 3 \\
        &\le (k+3)^2\binom{n-t-2}{k-t-2}.
    \end{align*}

    For the second function, we use the following result which follows from several repeated applications of Pascal's identity: if $a, b$ are nonnegative integers, and $s < a$ is a nonnegative integer, then 
    \begin{equation}\label{eqn:pascal}
    \binom{a}{b} - \binom{a-s}{b} \le s\binom{a-1}{b-1}.
    \end{equation}
    Applying \eqref{eqn:pascal} to the function $f_2$ gives
    \begin{align*}
        f_2(n, k, t) &\le \binom{n-t-2}{k-t-2} + (t+2)(k-t)\binom{n-t-3}{k-t-2} + \binom{t+2}{2}\\
        & < (1 + (t+2)(k-t))\binom{n-t-2}{k-t-2} + \binom{t+2}{2}\\
        & \le (k+3)^2\binom{n-t-2}{k-t-2}. 
    \end{align*}

    For the third function, using $\binom{t+4}{2} \ge 2(t+4)$ for $t\ge 1$ and two applications of Pascal's identity, we obtain 
    \begin{align*}
        f_3(n, k, t) &\le \binom{t+4}{2}\left(\binom{n-t-4}{k-t-2}+2\binom{n-t-4}{k-t-3} + \binom{n-t-4}{k-t-4}\right)\\
        &=\binom{t+4}{2}\binom{n-t-2}{k-t-2}\\
        &\le (k+3)^2\binom{n-t-2}{k-t-2}.
    \end{align*}
    
\end{proof}

\begin{proposition}\label{prop:k=t+3}
    If $k-t \ge 3$, $n\ge 10t^2k^4$, and $\tau_t(\cF) \ge t+2$, then $\delta(\cF) < \delta(\cH(n, k, t))$.
\end{proposition}

\begin{proof}
    Observe that 
    \[\binom{t+3}{2}(k-t+1)^4 \le \binom{t+3}{2}k^4 \le 6t^2k^4 < 10t^2k^4.\]
    Hence, by Lemma~\ref{lem:kt+3ub} and \eqref{eqn:delta}, we have 
    \[\delta(\cF) \le \frac{k|\cF|}{n} \le \frac{k(k+3)^2}{n}\binom{n-t-2}{k-t-2} < \binom{n-t-2}{k-t-2} \le \delta(\cH(n, k, t)).\]
\end{proof}

\subsubsection{The case \texorpdfstring{$k-t = 2$}{}}

In the case that $k=t+2$ and $\tau_t(\cF) = t+2$, a sharp upper bound on the size of $\cF$ was proved by Frankl~\cite{Fra}. 

\begin{lemma}[Frankl~\cite{Fra}]\label{lem:fra}
    Suppose $k\ge 3$ and $\cF \subset \binom{[n]}{k}$ is a $(k-2)$-intersecting family with $\tau_{k-2}(\cF) = k$. Then 
    \[|\cF| \le \binom{k+2}{2}.\]
\end{lemma}

Lemma~\ref{lem:fra} straightforwardly gives the desired upper bound. 

\begin{proposition}\label{prop:k=t+2}
If $k=t+2$, $n\ge 10k^4t^2$, and $\tau_{t}(\cF) = t+2$, then $\delta(\cF) = 0 < \delta(\cH(n, t+2, t))$. 
\end{proposition}

\begin{proof}
    By Lemma~\ref{lem:fra} and \eqref{eqn:delta}, 
    \[\delta(\cF) \le \frac{k|\cF|}{n} \le \frac{k(k+1)(k+2)}{2n} < 1.\]
    Since degrees are integers, we have $\delta(\cF) = 0 < \delta(\cH(n, t+2, t))$. 
\end{proof}

\subsection{Completing the proof of Theorem~\ref{thm:degnontriv}}

\begin{proof}[Proof of Theorem~\ref{thm:degnontriv}]
If $k=t+1$, then a nontrivial $t$-intersecting family $\cF \subset \binom{[n]}{t+1}$ is a subfamily of the complete $(t+1)$-uniform hypergraph on $t+2$ vertices, which is a copy of $\cA(n, k, t)$. 

We assume $k\ge t+2$. If $\tau_t(\cF) = t+1$, then by Proposition~\ref{prop:t+1coverbd}, we have $\delta(\cF) < \delta(\cH(n, k, t))$ unless $\cF$ is contained in a copy of $\cH(n, k, t)$ or $\cA(n, k, t)$. If on the other hand $\tau_t(\cF) \ge t+2$, then Propositions~\ref{prop:k=t+3} and \ref{prop:k=t+2} imply that $\delta(\cF) < \delta(\cH(n, k, t))$, completing the proof. 
\end{proof}

\section*{Acknowledgement}

The main arguments in the paper were developed with ChatGPT. All arguments in the paper have been independently written and verified by the author.

\end{document}